\documentclass[aos,preprint,addressasfootnote]{imsart}
\RequirePackage{amsthm,amsmath,amsfonts,amssymb,dsfont}
\RequirePackage[authoryear,round]{natbib}
\RequirePackage[colorlinks=true,citecolor=blue,linkcolor=blue,urlcolor=blue]{hyperref}

\startlocaldefs
\DeclareMathSizes{11}{11}{7.7}{5}
\setpkgattr{title}{case}{}
\setpkgattr{title}{size}{\Large\bfseries}
\setpkgattr{author}{prefix}{}
\setpkgattr{author}{size}{\normalsize\upshape}
\setpkgattr{runninghead}{case}{}
\setpkgattr{runninghead}{size}{\normalsize}
\setpkgattr{pagenumber}{size}{\normalsize}
\setpkgattr{abstract}{size}{\normalsize\upshape\mdseries}
\setpkgattr{thebibliography}{size}{\normalsize}
\setpkgattr{keyword}{KWD}{Keywords.}
\setpkgattr{keywordname}{size}{\bfseries\upshape\hypersetup{urlcolor=black}}

\setpkgattr{copyright}{text}{\strut}
\renewcommand{\section}{%
   \@startsection{section}{1}{0pt}{\medskipamount}{-10pt}{\normalsize\bfseries\upshape}}
\renewcommand{\subsection}{%
   \@startsection{subsection}{2}{0pt}{\medskipamount}{-10pt}{\normalsize\bfseries\upshape}}
\renewcommand{\paragraph}{%
   \@startsection{paragraph}{4}{0pt}{\smallskipamount}{-10pt}{\normalsize\bfseries\upshape}}
\AtBeginEnvironment{thebibliography}{%
   \patchcmd{\specialsection}{\normalsize\centering\MakeTextUppercase}{\large\raggedright\bfseries}{}%
      {\PackageWarning{main}{Could not apply the bibliography heading style}}}
\theoremstyle{plain}
\newtheorem{lemma}{Lemma}
\theoremstyle{definition}
\newtheorem{remark}{Remark}
\newcommand{\AuthorEmail}{t.takabatake.es@osaka-u.ac.jp}
\newcommand{\Indi}{\mathds{1}}
\newcommand{\dd}{\,\mathrm{d}}
\newcommand{\op}{\mathrm{op}}
\newcommand{\C}{\mathbb{C}}
\newcommand{\R}{\mathbb{R}}
\newcommand{\T}{\mathbb{T}}
\newcommand{\proofcase}[1]{%
   \par\addvspace{0.1cm}%
   \noindent\textbf{Case}~#1.\enspace\ignorespaces}
\endlocaldefs

\begin{document}
\begin{frontmatter}
\pdfsubject{}
\title{On a sharp spectral norm bound for Toeplitz matrices\\ under power-law conditions at the origin}
\runtitle{A sharp spectral norm bound for Toeplitz matrices}
\runauthor{T. Takabatake}

\begin{aug}
\author[A]{\fnms{Tetsuya}~\snm{Takabatake}}
\address[A]{Graduate School of Engineering Science, The University of Osaka, \href{mailto:\AuthorEmail}{\AuthorEmail}}
\end{aug}

\begin{abstract}
Using a local estimate for trigonometric polynomials, we correct the proof of Lemma~5.3 in \citet{Dahlhaus-1989}.
We bound the spectral norm of a Toeplitz matrix multiplied on both sides by the inverse square roots of two positive definite Toeplitz matrices.
We assume a power-law upper bound on the absolute value of the middle matrix's generating function and power-law lower bounds on the other two.
We use positive exponents for power laws that diverge at the origin.
If the exponent for the middle matrix does not exceed the arithmetic mean of the other two, the spectral norm remains bounded as the matrix dimension increases.
Otherwise, our upper bound grows as a power of the matrix dimension.
We obtain the exponent by subtracting this mean from the exponent for the middle matrix.
We also show that the growth rate in our bound cannot be improved for any admissible triple of exponents.
\end{abstract}

\begin{keyword}
\kwd{Toeplitz matrices}
\kwd{spectral norm}
\kwd{long-range dependence}
\kwd{trigonometric polynomials}
\end{keyword}
\begin{keyword}[class=MSC]
\kwdgroup[type=primary]{\kwd{62M10}}
\kwdgroup[type=secondary]{\kwd{15B05}}
\end{keyword}
\end{frontmatter}

\section{A gap in the proof of a spectral norm bound for Toeplitz matrices}\label{sec:intro}
The proof of Lemma~5.3 in \citet{Dahlhaus-1989} expresses the squared spectral norm as the supremum of a ratio of integrals over a class of probability densities generated by trigonometric polynomials.
To obtain an upper bound, \citet{Dahlhaus-1989} enlarges this class to include all probability densities bounded by the matrix dimension $n$.
The gap arises in evaluating the supremum over this enlarged class.
As \citet[Remark~3]{Chong-Mies-2025} show, the probability density function proposed by \citet{Dahlhaus-1989} need not attain this supremum.
\citet{Dahlhaus-2006} addresses a separate issue by relaxing assumption~(A9).

In the remainder of this section, we review the original argument and illustrate the gap in the maximization step.
In Section~\ref{sec:proof}, we give a corrected proof of Lemma~5.3 using a local estimate for trigonometric polynomials.
We also show that the exponent in the spectral norm bound cannot be reduced under the stated assumptions.

\paragraph*{Notation}
For $x\in\R$, write $x_+:=\max\{x,0\}$.
Let $L_{\R}^1([-\pi,\pi])$ and $L_{\C}^1([-\pi,\pi])$ denote the spaces of real- and complex-valued Lebesgue integrable functions, respectively.
For each integer $n\ge1$ and $x\in\R$, let $\boldsymbol{e}_n(x):=(e^{\mathrm{i} x},\ldots,e^{\mathrm{i} nx})^\top\in\C^n$.
For $f\in L_{\C}^1([-\pi,\pi])$, define the Toeplitz matrix
\begin{align*}
   T_n(f):=\left(\int_{-\pi}^{\pi}e^{\mathrm{i}(j-k)x}f(x)\dd x\right)_{j,k=1,\dots,n}
   =\int_{-\pi}^{\pi}f(x)\boldsymbol{e}_n(x)\boldsymbol{e}_n(x)^*\dd x.
\end{align*}
Let $\|\cdot\|$ denote the Euclidean norm on $\C^n$.
For $A\in\C^{n\times n}$, the spectral norm, i.e., the operator norm induced by the Euclidean norm, is given by
\begin{align*}
   \|A\|_{\op}:=\sup_{\boldsymbol{v}\in\C^n\setminus\{0\}}\frac{\|A\boldsymbol{v}\|}{\|\boldsymbol{v}\|}
   =\sup_{\boldsymbol{v}\in\C^n,\,\|\boldsymbol{v}\|=1}\|A\boldsymbol{v}\|=\sup_{\boldsymbol{v}_1,\boldsymbol{v}_2\in\C^n,\,\|\boldsymbol{v}_1\|=\|\boldsymbol{v}_2\|=1}|\boldsymbol{v}_1^*A\boldsymbol{v}_2|.
\end{align*}

\paragraph*{Dahlhaus's argument}
Let $f,g\in L_{\R}^1([-\pi,\pi])$ be even and satisfy the power-law bounds
\begin{align*}
   f(x)\ge c|x|^{-\alpha},\qquad 0\le g(x)\le C|x|^{-\beta}
\end{align*}
for almost every $x\in[-\pi,\pi]\setminus\{0\}$, where $c,C>0$ and $0<\alpha,\beta<1$.
Allowing $g$ to vanish, we formulate the bound in \citet[Lemma~5.3]{Dahlhaus-1989} as
\begin{align}
   \label{eq:bound}
   \big\|T_n(f)^{-1/2}T_n(g)^{1/2}\big\|_{\op}
   =\big\|T_n(g)^{1/2}T_n(f)^{-1/2}\big\|_{\op}
   =O\big(n^{(\beta-\alpha)_+/2}\big).
\end{align}
To locate the gap in the proof of~\eqref{eq:bound}, we examine how Dahlhaus uses a supremum over probability densities to bound the squared norm.
For $\boldsymbol{w}=(w_1,\ldots,w_n)^\top\in\C^n$ and $x\in\R$, put $P_{\boldsymbol{w}}(x):=\boldsymbol{e}_n(x)^*\boldsymbol{w}=\sum_{j=1}^n w_je^{-\mathrm{i} jx}$.
By the integral representation,
\begin{align}
   \label{eq:quadratic}
   \boldsymbol{w}^*T_n(f)\boldsymbol{w}=\int_{-\pi}^{\pi}f(x)|P_{\boldsymbol{w}}(x)|^2\dd x,\quad
   \int_{-\pi}^{\pi}|P_{\boldsymbol{w}}(x)|^2\dd x=\boldsymbol{w}^*T_n(1)\boldsymbol{w}=2\pi\|\boldsymbol{w}\|^2.
\end{align}
Since $f>0$ and $g\ge0$ almost everywhere, \eqref{eq:quadratic} shows that $T_n(f)$ is positive definite and $T_n(g)$ is positive semidefinite.
Setting $\boldsymbol{w}:=T_n(f)^{-1/2}\boldsymbol{v}$ and using the first identity in~\eqref{eq:quadratic}, we obtain
\begin{align*}
   \big\|T_n(g)^{1/2}T_n(f)^{-1/2}\big\|_{\op}^2
   &=\sup_{\boldsymbol{v}\in\C^n\setminus\{0\}}
   \frac{\boldsymbol{v}^*T_n(f)^{-1/2}T_n(g)T_n(f)^{-1/2}\boldsymbol{v}}{\|\boldsymbol{v}\|^2}\\
   &=\sup_{\boldsymbol{w}\in\C^n\setminus\{0\}}
   \frac{\boldsymbol{w}^*T_n(g)\boldsymbol{w}}{\boldsymbol{w}^*T_n(f)\boldsymbol{w}}
   =\sup_{\boldsymbol{w}\in\C^n\setminus\{0\}}
   \frac{\int_{-\pi}^{\pi}g(x)|P_{\boldsymbol{w}}(x)|^2\dd x}{\int_{-\pi}^{\pi}f(x)|P_{\boldsymbol{w}}(x)|^2\dd x}.
\end{align*}
Dividing both integrals by $2\pi\|\boldsymbol{w}\|^2$ replaces $|P_{\boldsymbol{w}}(x)|^2$ by
\begin{align*}
   h_{\boldsymbol{w}}(x):=\frac{|P_{\boldsymbol{w}}(x)|^2}{2\pi\|\boldsymbol{w}\|^2},\qquad \boldsymbol{w}\in\C^n\setminus\{0\},\quad x\in[-\pi,\pi].
\end{align*}
Let $\mathcal P_n$ be the class of probability densities on $[-\pi,\pi]$ bounded by $n$.
By the second identity in~\eqref{eq:quadratic} and the Cauchy--Schwarz inequality,
\begin{align*}
   \int_{-\pi}^{\pi}h_{\boldsymbol{w}}(x)\dd x=1,\qquad
   0\le h_{\boldsymbol{w}}(x)\le\frac{\|\boldsymbol{e}_n(x)\|^2}{2\pi}=\frac{n}{2\pi}<n\quad(x\in[-\pi,\pi]),
\end{align*}
so that $h_{\boldsymbol{w}}\in\mathcal P_n$.
For $\gamma<1$ and an essentially bounded measurable function $h\colon[-\pi,\pi]\to\R$, let $I_\gamma(h):=\int_{-\pi}^{\pi}|x|^{-\gamma}h(x)\dd x$.
Applying the power-law bounds and then enlarging the class of probability densities, we obtain
\begin{align}
   \big\|T_n(g)^{1/2}T_n(f)^{-1/2}\big\|_{\op}^2
   &=\sup_{\boldsymbol{w}\in\C^n\setminus\{0\}}\frac{\int_{-\pi}^{\pi}g(x)h_{\boldsymbol{w}}(x)\dd x}{\int_{-\pi}^{\pi}f(x)h_{\boldsymbol{w}}(x)\dd x}\notag\\
   &\le\frac{C}{c}\sup_{\boldsymbol{w}\in\C^n\setminus\{0\}}\frac{I_\beta(h_{\boldsymbol{w}})}{I_\alpha(h_{\boldsymbol{w}})}
   \le\frac{C}{c}\sup_{h\in\mathcal P_n}\frac{I_\beta(h)}{I_\alpha(h)}.\label{eq:quotient}
\end{align}
For $\beta\le\alpha$, we have $|x|^{-\beta}=|x|^{\alpha-\beta}|x|^{-\alpha}\le\pi^{\alpha-\beta}|x|^{-\alpha}$ for $0<|x|\le\pi$.
Integrating against $h(x)\dd x$ gives $I_\beta(h)\le\pi^{\alpha-\beta}I_\alpha(h)$ for all $h\in\mathcal P_n$, so that~\eqref{eq:quotient} implies~\eqref{eq:bound}.
For $\beta>\alpha$, the gap lies in the claim that the probability density $h_n^{\mathrm{D}}(x):=n\Indi_{\{|x|<1/(2n)\}}$ attains the last supremum in~\eqref{eq:quotient}.
The same claim appears in the proof of a lemma attributed to H.~Dehling by \citet[p.~80]{Taqqu-1987}.
For $\gamma<1$,
\begin{align*}
   I_\gamma(h_n^{\mathrm{D}})=2n\int_0^{1/(2n)}x^{-\gamma}\dd x=\frac{(2n)^\gamma}{1-\gamma},\qquad
   \frac{I_\beta(h_n^{\mathrm{D}})}{I_\alpha(h_n^{\mathrm{D}})}=(2n)^{\beta-\alpha}\frac{1-\alpha}{1-\beta}.
\end{align*}
However, as the example in \citet[Remark~3]{Chong-Mies-2025} shows, the last bound in~\eqref{eq:quotient} can be too weak to prove~\eqref{eq:bound}.
In our notation, they take $(\alpha,\beta)=(1/2,2/3)$.
Let $h_n^{\mathrm{CM}}$ denote their probability density extended by zero to $[-\pi,0)$.
Then $h_n^{\mathrm{CM}}\in\mathcal P_n$, and the ratio $I_\beta(h)/I_\alpha(h)$ in~\eqref{eq:quotient} has order $n^{1/3}$ for $h=h_n^{\mathrm{CM}}$, whereas it has order $n^{1/6}$ for $h=h_n^{\mathrm{D}}$.

\section{Proof of the spectral norm bound and sharpness of the exponent}\label{sec:proof}
To prove~\eqref{eq:bound}, it suffices to bound $\big\|T_n(f)^{-1/2}T_n(g)T_n(f)^{-1/2}\big\|_{\op}$ by a constant times $n^{(\beta-\alpha)_+}$.
Lemma~\ref{lem:opnorm} below allows the two outer factors to involve different functions $f_1$ and $f_2$.

\begin{lemma}\label{lem:opnorm}
   Let $\alpha_1,\alpha_2,\beta<1$ and put $\bar\alpha:=(\alpha_1+\alpha_2)/2$.
   Suppose $f_1,f_2\in L_{\R}^1([-\pi,\pi])$ and $g\in L_{\C}^1([-\pi,\pi])$ satisfy
   \begin{align*}
      f_k(x)\ge c_k|x|^{-\alpha_k}\quad(k=1,2),\qquad |g(x)|\le C|x|^{-\beta}
   \end{align*}
   for almost every $x\in[-\pi,\pi]\setminus\{0\}$, where $c_1,c_2>0$ and $C\ge0$.
   Then, for every $n\ge1$,
   \begin{align*}
      \big\|T_n(f_1)^{-1/2}T_n(g)T_n(f_2)^{-1/2}\big\|_{\op}
      \le\frac{C K(\alpha_1,\alpha_2,\beta)}{\sqrt{c_1c_2}}\,n^{(\beta-\bar\alpha)_+},
   \end{align*}
   where
   \begin{align*}
      K(\alpha_1,\alpha_2,\beta):=\pi^{(\bar\alpha-\beta)_+}+\frac{2L(\alpha_1)L(\alpha_2)}{1-\beta},\qquad
      L(\alpha):=\frac{2+\pi}{\pi\sqrt{1-(\alpha_+)^2}}\quad(\alpha<1).
   \end{align*}
\end{lemma}

\paragraph*{Deduction of~\eqref{eq:bound} for all $\alpha,\beta<1$}
Recall that $g\ge0$ and set $A:=T_n(g)^{1/2}T_n(f)^{-1/2}$.
Applying Lemma~\ref{lem:opnorm} with $f_1=f_2=f$, $\alpha_1=\alpha_2=\alpha$ and $c_1=c_2=c$ gives
\begin{align*}
   \|A\|_{\op}^2=\|A^*A\|_{\op}=\big\|T_n(f)^{-1/2}T_n(g)T_n(f)^{-1/2}\big\|_{\op}
   \le\frac{C K(\alpha,\alpha,\beta)}{c}\,n^{(\beta-\alpha)_+}.
\end{align*}
Taking square roots and using $\|A^*\|_{\op}=\|A\|_{\op}$ proves \eqref{eq:bound}.

\begin{remark}
   \citet{Dahlhaus-1989} uses Lemma~5.3 to prove Lemma~5.4 and Theorem~5.1.
   \citet{Lieberman-Rosemarin-Rousseau-2012} use the extension of Lemma~5.3 to $\alpha,\beta<1$ in proving their Theorem~1.
   In the full version of their paper (Appendix~B, Lemma~2), they state that the squared norm in~\eqref{eq:quotient} is $O(n^{(\beta-\alpha)_+})$.
   They omit the proof for brevity, noting that it is similar to Dahlhaus's proof of Lemma~5.3.
   \citet[Lemma~3.1]{Cohen-Gamboa-Lacaux-Loubes-2013} state this extension in the form~\eqref{eq:bound}, citing the full version of the paper by \citet{Lieberman-Rosemarin-Rousseau-2012}.
\end{remark}

\subsection{The one-sided Dirichlet kernel and related estimates}\label{sec:kernel}
Let $\T:=\R/(2\pi\mathbb{Z})$ denote the one-dimensional torus.
For $x\in\R$, define
\begin{align*}
   D_n(x):=\sum_{j=1}^n e^{-\mathrm{i}jx},\qquad |x|_{\T}:=\min_{j\in\mathbb{Z}}|x-2\pi j|.
\end{align*}
Note that $|x|_{\T}=|x|$ for $|x|\le\pi$.
Since $D_n(x-y)=\boldsymbol{e}_n(x)^*\boldsymbol{e}_n(y)$ for $x,y\in\R$, we obtain the following reproducing formula for $x\in\R$ and $\boldsymbol{w}\in\C^n$:
\begin{align}
   \label{eq:reproducing}
   \frac1{2\pi}\int_{-\pi}^{\pi}D_n(x-y)P_{\boldsymbol{w}}(y)\dd y
   =\boldsymbol{e}_n(x)^*\underbrace{\left(\frac1{2\pi}\int_{-\pi}^{\pi}\boldsymbol{e}_n(y)\boldsymbol{e}_n(y)^*\dd y\right)}_{=I_n}\boldsymbol{w}
   =P_{\boldsymbol{w}}(x).
\end{align}

By the triangle inequality, $|D_n(x)|\le D_n(0)=n$ for $x\in\R$.
For $x\in\R\setminus 2\pi\mathbb{Z}$, the geometric sum formula gives
\begin{align*}
   |D_n(x)|=\left|\frac{1-e^{-\mathrm{i}nx}}{1-e^{-\mathrm{i}x}}\right|
   =\frac{|\sin(nx/2)|}{|\sin(x/2)|}.
\end{align*}
Applying the elementary bounds $|u|_{\T}/\pi\le|\sin(u/2)|=\sin(|u|_{\T}/2)\le\min\{1,|u|_{\T}/2\}$ for $u\in\R$ to the numerator and denominator gives
\begin{align*}
   \frac{2|nx|_{\T}}{\pi|x|_{\T}}
   =\frac{|nx|_{\T}/\pi}{|x|_{\T}/2}
   \le |D_n(x)|\le\frac{1}{|x|_{\T}/\pi}=\frac{\pi}{|x|_{\T}}\quad (x\in\R\setminus 2\pi\mathbb{Z}).
\end{align*}
Since $|nx|_{\T}=n|x|_{\T}$ whenever $n|x|_{\T}\le\pi$ and $D_n(x)=n$ for $x\in2\pi\mathbb Z$, we obtain
\begin{align}
   \label{eq:kernel}
   |x|_{\T}\,|D_n(x)|\le\pi\quad (x\in\R),\qquad
   |D_n(x)|\ge\frac{2n}{\pi}\quad (|x|_{\T}\le\pi/n).
\end{align}
To apply the reproducing formula~\eqref{eq:reproducing} near zero, we bound $|D_n(x-y)|$ in terms of $|y|_{\T}$.
For $x,y\in\R$ with $|x|_{\T}\le 1/n$, the triangle inequality for $|\cdot|_{\T}$, $|D_n(x-y)|\le n$, and the first inequality in~\eqref{eq:kernel} give
\begin{align*}
   |y|_{\T}\,|D_n(x-y)|
   \le (|x|_{\T}+|x-y|_{\T})|D_n(x-y)|
   \le n|x|_{\T}+\pi\le 1+\pi.
\end{align*}
To keep the bound finite when $|y|_{\T}=0$, we add $|D_n(x-y)|/n\le1$ to the last inequality.
This gives $(1/n+|y|_{\T})|D_n(x-y)|\le2+\pi$, so that
\begin{align}
   \label{eq:shifted}
   |D_n(x-y)|\le\frac{(2+\pi)n}{1+n|y|_{\T}}\quad (|x|_{\T}\le 1/n,\ y\in\R).
\end{align}

For $-1<\alpha<1$, we split at $s=1$ and use $(1+s)^2\ge\max\{1,s^2\}$ to obtain
\begin{align}
   \label{eq:power-integral}
   \int_0^{n\pi}\frac{s^\alpha}{(1+s)^2}\dd s
   \le\int_0^1s^\alpha\dd s+\int_1^\infty s^{\alpha-2}\dd s
   =\frac{1}{1+\alpha}+\frac{1}{1-\alpha}=\frac{2}{1-\alpha^2}.
\end{align}

\subsection{Proof of Lemma~\textup{\ref{lem:opnorm}}}\label{sec:upper}
Fix any two unit vectors $\boldsymbol{v}_1,\boldsymbol{v}_2\in\C^n$.
For $k=1,2$, $T_n(f_k)$ is positive definite since $f_k>0$ almost everywhere.
Put $\boldsymbol{w}_k:=T_n(f_k)^{-1/2}\boldsymbol{v}_k$.
By the first identity in~\eqref{eq:quadratic},
\begin{align}
   \label{eq:weighted}
   \int_{-\pi}^{\pi}f_k(y)|P_{\boldsymbol{w}_k}(y)|^2\dd y
   =\boldsymbol{w}_k^*T_n(f_k)\boldsymbol{w}_k=\|\boldsymbol{v}_k\|^2=1,\qquad k=1,2.
\end{align}
The integral representation of $T_n(g)$ gives
\begin{align}
   \label{eq:bilinear}
   \boldsymbol{v}_1^*T_n(f_1)^{-1/2}T_n(g)T_n(f_2)^{-1/2}\boldsymbol{v}_2
   =\boldsymbol{w}_1^*T_n(g)\boldsymbol{w}_2
   =\int_{-\pi}^{\pi}g(x)\overline{P_{\boldsymbol{w}_1}(x)}P_{\boldsymbol{w}_2}(x)\dd x.
\end{align}
We first bound the integral over $1/n<|x|\le\pi$.
The Cauchy--Schwarz inequality gives
\begin{align*}
   \int_{1/n<|x|\le\pi}\prod_{k=1}^2\big(\sqrt{f_k(x)}\,|P_{\boldsymbol{w}_k}(x)|\big)\dd x
   \le\prod_{k=1}^2\left(\int_{-\pi}^{\pi}f_k(x)|P_{\boldsymbol{w}_k}(x)|^2\dd x\right)^{1/2}=1,
\end{align*}
where we extended both integrals on the right to $[-\pi,\pi]$ and used~\eqref{eq:weighted} for $k=1,2$.
For almost every $x$ with $1/n<|x|\le\pi$, we have
\begin{align*}
   \frac{|g(x)|}{\sqrt{f_1(x)f_2(x)}}
   \le\frac{C}{\sqrt{c_1c_2}}\,|x|^{\bar\alpha-\beta}
   \le\frac{C}{\sqrt{c_1c_2}}
   \begin{cases}
      \pi^{\bar\alpha-\beta}&\mbox{if}\quad\beta\le\bar\alpha,\\
      n^{\beta-\bar\alpha}&\mbox{if}\quad\beta>\bar\alpha.
   \end{cases}
\end{align*}
Combining these estimates, we obtain
\begin{align}
   \int_{1/n<|x|\le\pi}|g(x)P_{\boldsymbol{w}_1}(x)P_{\boldsymbol{w}_2}(x)|\dd x
   &=\int_{1/n<|x|\le\pi}\frac{|g(x)|}{\sqrt{f_1(x)f_2(x)}}\prod_{k=1}^2\big(\sqrt{f_k(x)}\,|P_{\boldsymbol{w}_k}(x)|\big)\dd x\notag\\
   &\le\operatorname*{ess\,sup}_{1/n<|x|\le\pi}\frac{|g(x)|}{\sqrt{f_1(x)f_2(x)}}
   \le\frac{C}{\sqrt{c_1c_2}}\,\pi^{(\bar\alpha-\beta)_+}n^{(\beta-\bar\alpha)_+}.\label{eq:outer}
\end{align}
To bound the integral over $|x|\le1/n$, we use the local estimate
\begin{align}
   \label{eq:local}
   |P_{\boldsymbol{w}_k}(x)|\le\frac{L(\alpha_k)}{\sqrt{c_k}}\,n^{(1-\alpha_k)/2},\qquad |x|\le\frac{1}{n},\quad k=1,2.
\end{align}
Before proving~\eqref{eq:local}, we show how it leads to the bound in Lemma~\ref{lem:opnorm}.
Multiplying the bounds in~\eqref{eq:local} for $k=1,2$ gives the factor $n^{(1-\alpha_1)/2}n^{(1-\alpha_2)/2}=n^{1-\bar\alpha}$.
Since $|g(x)|\le C|x|^{-\beta}$ almost everywhere and $\beta<1$, we obtain
\begin{align}
   \int_{|x|\le1/n}|g(x)P_{\boldsymbol{w}_1}(x)P_{\boldsymbol{w}_2}(x)|\dd x
   &\le\frac{2C L(\alpha_1)L(\alpha_2)}{\sqrt{c_1c_2}}\,n^{1-\bar\alpha}\int_0^{1/n}x^{-\beta}\dd x\notag\\
   &=\frac{2C L(\alpha_1)L(\alpha_2)}{\sqrt{c_1c_2}}\,n^{1-\bar\alpha}\frac{n^{\beta-1}}{1-\beta}\notag\\
   &=\frac{C}{\sqrt{c_1c_2}}\frac{2L(\alpha_1)L(\alpha_2)}{1-\beta}\,n^{\beta-\bar\alpha}.\label{eq:inner}
\end{align}
We split the integral in~\eqref{eq:bilinear} at $|x|=1/n$ and apply the triangle inequality.
Using~\eqref{eq:outer} on $1/n<|x|\le\pi$ and~\eqref{eq:inner} on $|x|\le1/n$, we obtain
\begin{align*}
   \big|\boldsymbol{v}_1^*T_n(f_1)^{-1/2}T_n(g)T_n(f_2)^{-1/2}\boldsymbol{v}_2\big|
   \le\frac{C}{\sqrt{c_1c_2}}\left(\pi^{(\bar\alpha-\beta)_+}n^{(\beta-\bar\alpha)_+}+\frac{2L(\alpha_1)L(\alpha_2)}{1-\beta}\,n^{\beta-\bar\alpha}\right).
\end{align*}
Since $n^{\beta-\bar\alpha}\le n^{(\beta-\bar\alpha)_+}$, taking the supremum over all unit vectors $\boldsymbol{v}_1,\boldsymbol{v}_2\in\C^n$ gives the bound in Lemma~\ref{lem:opnorm} by the definition of $K(\alpha_1,\alpha_2,\beta)$.

\vspace{0.1cm}
It remains to prove~\eqref{eq:local}.
Fix $k\in\{1,2\}$ and $x\in[-1/n,1/n]$.
We treat the cases $\alpha_k\ge0$ and $\alpha_k<0$ separately.

\proofcase{$0\le\alpha_k<1$}
The reproducing formula~\eqref{eq:reproducing} and the Cauchy--Schwarz inequality give
\begin{align*}
   |P_{\boldsymbol{w}_k}(x)|^2
   &=\frac{1}{(2\pi)^2}\left|\int_{-\pi}^{\pi}\frac{D_n(x-y)}{\sqrt{f_k(y)}}\,\sqrt{f_k(y)}P_{\boldsymbol{w}_k}(y)\dd y\right|^2\\
   &\le\frac{1}{(2\pi)^2}\left(\int_{-\pi}^{\pi}\frac{|D_n(x-y)|^2}{f_k(y)}\dd y\right)
   \left(\int_{-\pi}^{\pi}f_k(y)|P_{\boldsymbol{w}_k}(y)|^2\dd y\right).
\end{align*}
By~\eqref{eq:weighted}, the integral of $f_k(y)|P_{\boldsymbol{w}_k}(y)|^2$ over $[-\pi,\pi]$ equals $1$.
Applying~\eqref{eq:shifted} and $1/f_k(y)\le |y|^{\alpha_k}/c_k$ to the remaining integral gives
\begin{align*}
   |P_{\boldsymbol{w}_k}(x)|^2
   &\le\frac{(2+\pi)^2n^2}{2\pi^2c_k}\int_0^\pi\frac{y^{\alpha_k}}{(1+ny)^2}\dd y\\
   &=\frac{(2+\pi)^2n^{1-\alpha_k}}{2\pi^2c_k}\int_0^{n\pi}\frac{s^{\alpha_k}}{(1+s)^2}\dd s
   \le\frac{L(\alpha_k)^2}{c_k}\,n^{1-\alpha_k},
\end{align*}
where the last inequality follows from~\eqref{eq:power-integral} with $\alpha=\alpha_k$.

\proofcase{$\alpha_k<0$}
By the Cauchy--Schwarz inequality, $|P_{\boldsymbol{w}_k}(y)|^2\le\|\boldsymbol{e}_n(y)\|^2\|\boldsymbol{w}_k\|^2=n\|\boldsymbol{w}_k\|^2$ for every $y\in\R$.
To prove~\eqref{eq:local}, it thus suffices to show that $\|\boldsymbol{w}_k\|^2\le n^{-\alpha_k}/c_k$, since $L(\alpha_k)=1+2/\pi>1$.
The lower bound $c_k|y|^{-\alpha_k}$ for $f_k(y)$ tends to zero as $y\to0$.
We therefore split the integral in the second identity in~\eqref{eq:quadratic} at $|y|=1/n$.
For almost every $y$ with $1/n<|y|\le\pi$, we have $f_k(y)\ge c_k|y|^{-\alpha_k}\ge c_kn^{\alpha_k}$.
Hence, by~\eqref{eq:weighted},
\begin{align*}
   \int_{1/n<|y|\le\pi}|P_{\boldsymbol{w}_k}(y)|^2\dd y
   \le\frac{n^{-\alpha_k}}{c_k}\int_{1/n<|y|\le\pi}f_k(y)|P_{\boldsymbol{w}_k}(y)|^2\dd y
   \le\frac{n^{-\alpha_k}}{c_k}.
\end{align*}
On $|y|\le1/n$, we use $|P_{\boldsymbol{w}_k}(y)|^2\le n\|\boldsymbol{w}_k\|^2$.
Combining the two estimates in the second identity in~\eqref{eq:quadratic} gives
\begin{align*}
   2\pi\|\boldsymbol{w}_k\|^2
   &=\int_{|y|\le1/n}|P_{\boldsymbol{w}_k}(y)|^2\dd y+\int_{1/n<|y|\le\pi}|P_{\boldsymbol{w}_k}(y)|^2\dd y\\
   &\le\frac{2}{n}\cdot n\|\boldsymbol{w}_k\|^2+\frac{n^{-\alpha_k}}{c_k}
   =2\|\boldsymbol{w}_k\|^2+\frac{n^{-\alpha_k}}{c_k}.
\end{align*}
Rearranging gives $2(\pi-1)\|\boldsymbol{w}_k\|^2\le n^{-\alpha_k}/c_k$.
Consequently, for every $x\in\R$,
\begin{align*}
   |P_{\boldsymbol{w}_k}(x)|^2\le n\|\boldsymbol{w}_k\|^2
   \le\frac{n^{1-\alpha_k}}{2(\pi-1)c_k}\le\frac{L(\alpha_k)^2}{c_k}\,n^{1-\alpha_k}.
\end{align*}
This proves~\eqref{eq:local} in both cases and completes the proof of Lemma~\ref{lem:opnorm}.\qed

\subsection{Sharpness of the exponent}\label{sec:sharp}
Fix $\alpha_1,\alpha_2,\beta<1$.
The exponent $(\beta-\bar\alpha)_+$ in Lemma~\ref{lem:opnorm} cannot be reduced under the stated assumptions.
To see this, it suffices to establish a matching lower bound for a single admissible triple.
Take $f_k(x):=|x|^{-\alpha_k}$, $k=1,2$, and $g(x):=|x|^{-\beta}$ for $0<|x|\le\pi$.
We show that, for some $\underline{K}(\alpha_1,\alpha_2,\beta)>0$ and all sufficiently large $n$,
\begin{align*}
   \big\|T_n(f_1)^{-1/2}T_n(g)T_n(f_2)^{-1/2}\big\|_{\op}
   \ge\underline{K}(\alpha_1,\alpha_2,\beta)\,n^{(\beta-\bar\alpha)_+}.
\end{align*}

\noindent To prove the lower bound, fix any $\boldsymbol{w}\in\C^n\setminus\{0\}$ and define the unit vectors
\begin{align*}
   \boldsymbol{v}_k:=\frac{T_n(f_k)^{1/2}\boldsymbol{w}}{\|T_n(f_k)^{1/2}\boldsymbol{w}\|}
   =\frac{T_n(f_k)^{1/2}\boldsymbol{w}}{(\boldsymbol{w}^*T_n(f_k)\boldsymbol{w})^{1/2}},\qquad k=1,2.
\end{align*}
Recall that $I_\gamma(h)=\int_{-\pi}^{\pi}|x|^{-\gamma}h(x)\dd x$ for $\gamma<1$.
Using $\boldsymbol{v}_1$ and $\boldsymbol{v}_2$ in the definition of the spectral norm gives
\begin{align}
   \big\|T_n(f_1)^{-1/2}T_n(g)T_n(f_2)^{-1/2}\big\|_{\op}
   &\ge\big|\boldsymbol{v}_1^*T_n(f_1)^{-1/2}T_n(g)T_n(f_2)^{-1/2}\boldsymbol{v}_2\big|\notag\\
   &=\frac{\boldsymbol{w}^*T_n(g)\boldsymbol{w}}{\prod_{k=1}^2(\boldsymbol{w}^*T_n(f_k)\boldsymbol{w})^{1/2}}
   =\frac{I_\beta(|P_{\boldsymbol{w}}|^2)}{\sqrt{I_{\alpha_1}(|P_{\boldsymbol{w}}|^2)I_{\alpha_2}(|P_{\boldsymbol{w}}|^2)}}.\label{eq:test}
\end{align}
The first equality in~\eqref{eq:test} uses $\boldsymbol{w}^*T_n(g)\boldsymbol{w}\ge0$, which holds since $g\ge0$ almost everywhere.
The second follows from the integral representation in~\eqref{eq:quadratic} for $g,f_1$ and $f_2$.
We choose $\boldsymbol{w}$ in~\eqref{eq:test} according to whether $\beta\le\bar\alpha$ or $\beta>\bar\alpha$.\nopagebreak

\proofcase{$\beta\le\bar\alpha$}
Take $\boldsymbol{w}=(1,0,\ldots,0)^\top$, so that $P_{\boldsymbol{w}}(x)=D_1(x)=e^{-\mathrm{i} x}$ for $x\in\R$.
Since $|D_1(x)|=1$, we have
\begin{align*}
   I_\gamma(|D_1|^2)=I_\gamma(1)=2\int_0^\pi x^{-\gamma}\dd x
   =\frac{2\pi^{1-\gamma}}{1-\gamma},\qquad \gamma<1.
\end{align*}
Thus the quotient in~\eqref{eq:test} is the positive constant
\begin{align*}
   \frac{I_\beta(1)}{\sqrt{I_{\alpha_1}(1)I_{\alpha_2}(1)}}
   =\frac{2\pi^{1-\beta}}{1-\beta}\cdot
   \frac{\sqrt{(1-\alpha_1)(1-\alpha_2)}}{2\pi^{1-\bar\alpha}}
   =\pi^{\bar\alpha-\beta}\frac{\sqrt{(1-\alpha_1)(1-\alpha_2)}}{1-\beta}.
\end{align*}

\proofcase{$\beta>\bar\alpha$}
We use a power of the one-sided Dirichlet kernel to concentrate $|P_{\boldsymbol{w}}|^2$ near zero.
Let $q$ be the smallest positive integer such that $2q+\alpha_k>1$ for $k=1,2$.
Fix $n\ge q$ and set $m_n:=\lfloor n/q\rfloor$.
For $1\le j\le n$, let $w_j$ be the coefficient of $e^{-\mathrm{i} jx}$ in $D_{m_n}(x)^q$.
Since only indices $q\le j\le qm_n\le n$ occur in the expansion, we have
\begin{align*}
   P_{\boldsymbol{w}}(x)=D_{m_n}(x)^q=\Bigg(\sum_{j=1}^{m_n} e^{-\mathrm{i} jx}\Bigg)\!\bigg.^q,\qquad x\in\R.
\end{align*}
In particular, if $\min\{\alpha_1,\alpha_2\}>-1$, then $q=1$ and $m_n=n$, so that $\boldsymbol{w}=\boldsymbol{e}_n(0)$ and $P_{\boldsymbol{w}}=D_n$.

By~\eqref{eq:kernel}, $|D_{m_n}(x)|\ge 2m_n/\pi$ for $|x|\le1/m_n$.
Hence the numerator in~\eqref{eq:test} satisfies
\begin{align}
   \label{eq:numerator}
   I_\beta(|D_{m_n}|^{2q})
   \ge2\left(\frac{2m_n}{\pi}\right)^{2q}\int_0^{1/m_n}x^{-\beta}\dd x
   =\frac{2(2/\pi)^{2q}}{1-\beta}\,m_n^{2q+\beta-1}.
\end{align}
For each integral in the denominator, we use $|D_{m_n}(x)|\le m_n$ on $|x|\le1/m_n$ and the bound $|D_{m_n}(x)|\le\pi/|x|$ from~\eqref{eq:kernel} on $1/m_n<|x|\le\pi$.
Thus, for $k=1,2$,
\begin{align}
   \label{eq:denominator}
   I_{\alpha_k}(|D_{m_n}|^{2q})
   \le2m_n^{2q}\int_0^{\frac{1}{m_n}}x^{-\alpha_k}\dd x+2\pi^{2q}\int_{\frac{1}{m_n}}^{\infty}x^{-2q-\alpha_k}\dd x
   =2\underline{L}_q(\alpha_k)m_n^{2q+\alpha_k-1},
\end{align}
where $\underline{L}_q(\alpha):=1/(1-\alpha)+\pi^{2q}/(2q+\alpha-1)$ for $1-2q<\alpha<1$.
Our choice of $q$ ensures that $2q+\alpha_k>1$, so the second integral converges.
Taking the geometric mean of the two bounds in~\eqref{eq:denominator} gives
\begin{align*}
   \sqrt{I_{\alpha_1}(|D_{m_n}|^{2q})I_{\alpha_2}(|D_{m_n}|^{2q})}
   \le 2\sqrt{\underline{L}_q(\alpha_1)\underline{L}_q(\alpha_2)}\,m_n^{2q+\bar\alpha-1}.
\end{align*}
Dividing the bound in~\eqref{eq:numerator} by this upper bound yields the factor $m_n^{2q+\beta-1}/m_n^{2q+\bar\alpha-1}=m_n^{\beta-\bar\alpha}$.
Since $m_n\ge n/(2q)$ and $\beta>\bar\alpha$, it follows from~\eqref{eq:test} that
\begin{align*}
   \big\|T_n(f_1)^{-1/2}T_n(g)T_n(f_2)^{-1/2}\big\|_{\op}
   \ge\frac{(2/\pi)^{2q}}{(1-\beta)\sqrt{\underline{L}_q(\alpha_1)\underline{L}_q(\alpha_2)}}\left(\frac{n}{2q}\right)^{\beta-\bar\alpha}.
\end{align*}
This proves the lower bound in both cases.\qed

\vspace{0.2cm}
\noindent\textbf{Funding.} This work was supported by JSPS KAKENHI Grant Number~JP26K00325.

\end{document}